\documentclass[11pt,a4paper]{article}
\usepackage[T1]{fontenc}
\usepackage[utf8]{inputenc}
\usepackage{lmodern}
\usepackage[margin=27mm,headheight=14pt]{geometry}
\usepackage{amsmath,amssymb,amsthm,mathrsfs,mathtools}
\usepackage{enumitem,xcolor,fancyhdr,booktabs,tikz,float}
\usetikzlibrary{arrows.meta,positioning}
\usepackage[hidelinks]{hyperref}
\numberwithin{equation}{section}
\newtheorem{theorem}{Theorem}[section]
\newtheorem{lemma}[theorem]{Lemma}
\newtheorem{proposition}[theorem]{Proposition}
\newtheorem{corollary}[theorem]{Corollary}
\theoremstyle{definition}
\newtheorem{definition}[theorem]{Definition}
\theoremstyle{remark}
\newtheorem{remark}[theorem]{Remark}
\newcommand{\R}{\mathbb R}
\newcommand{\USC}{\operatorname{USC}}
\newcommand{\LSC}{\operatorname{LSC}}
\newcommand{\E}{\mathbb E}
\newcommand{\Prob}{\mathbb P}
\newcommand{\cL}{\mathcal L}

\setlist{nosep}
\tikzset{resultbox/.style={draw=black!60,rounded corners=2pt,align=center,
text width=0.86\textwidth,inner xsep=8pt,inner ysep=7pt,font=\small},
resultarrow/.style={-{Latex[length=2mm]},thick,draw=black!65}}
\hypersetup{pdftitle={Local monotonicity and comparison without a boundary condition for degenerate Hamilton-Jacobi-Bellman equations},pdfauthor={Xun Zhu}}
\title{Local monotonicity and comparison without a boundary condition for degenerate Hamilton--Jacobi--Bellman equations}
\author{Xun Zhu\\[4pt]
\small School of Mathematical Sciences, Beijing Normal University\\
\small Beijing 100875, China\\
\small\href{mailto:202431130041@mail.bnu.edu.cn}{202431130041@mail.bnu.edu.cn}}
\date{}
\begin{document}
\maketitle
\begin{abstract}
We study degenerate parabolic Hamilton--Jacobi--Bellman equations with an absolute-value Hamiltonian on the half-line, and investigate how the local structure of solutions near zero affects comparison and uniqueness when no boundary condition is prescribed there. In the asymptotic power-law regime considered here, the linear diffusions associated with the positive and negative extremal controls have, respectively, an entrance and an exit boundary at zero. The uniform endpoint barrier conditions used in existing comparison results cannot hold for both operators. Local nondecreasingness of the subsolution near zero selects the positive-drift linear operator in upper contact tests and yields comparison between semicontinuous subsolutions and supersolutions of the original nonlinear equation. This local structural condition is imposed only on the subsolution; the supersolution need not be monotone, neither function need extend continuously to zero, and arbitrary finite polynomial growth is allowed at infinity. The comparison principle also gives uniqueness and minimality of a monotone solution whenever one exists. Two bounded continuous solutions with the same zero initial data show that uniqueness can fail when the local restriction is removed, thereby contrasting two solution classes for the same degeneracy parameters. As a supplementary calculation, when the diffusion coefficient is quadratic, we determine the Laplace transform of the first hitting time of zero for the negative-drift linear diffusion and its confluent hypergeometric representation.
\end{abstract}

\section{Introduction}\label{sec:intro}
\subsection{Background and related work}
We study the degenerate parabolic Hamilton--Jacobi--Bellman (HJB) initial-value problem on the half-line
\begin{equation}\label{eq:main}
 u_t-a(x)u_{xx}-b(x)|u_x|=0,
 \qquad (t,x)\in Q_T:=(0,T)\times(0,\infty),
\end{equation}
\begin{equation}\label{eq:initial}
 u(0,x)=g(x),\qquad x>0.
\end{equation}
Initially, no boundary condition is prescribed at zero. The coefficients \(a,b\) are strictly positive in the interior and satisfy, as \(x\downarrow0\),
\begin{equation}\label{eq:asymptotic}
 a(x)\sim A_0x^\alpha,\qquad b(x)\sim B_0x^\beta,
 \qquad A_0,B_0>0,
\end{equation}
where
\begin{equation}\label{eq:parameter}
 0\le\beta<1,\qquad \alpha>\beta+1.
\end{equation}
Here \(f\sim h\) means \(f/h\to1\). In particular, \(a(x)\to0\). When \(\beta=0\), however, \(b(x)\to B_0>0\), so the first-order coefficient does not vanish at zero.

The absolute-value term has the following control representation: for every $q,X\in\mathbb R$,
\begin{equation}\label{eq:control-sup}
 a(x)X+b(x)|q|
 =\sup_{\vartheta\in[-1,1]}\{a(x)X+\vartheta b(x)q\}.
\end{equation}
For a fixed control parameter $\vartheta$, the associated linear diffusion operator is
$\mathcal L_\vartheta=a(x)\partial_{xx}+\vartheta b(x)\partial_x$.
In particular, $\vartheta=\pm1$ gives
\begin{equation}\label{eq:branches}
 \mathcal L_+=a(x)\partial_{xx}+b(x)\partial_x,
 \qquad
 \mathcal L_-=a(x)\partial_{xx}-b(x)\partial_x.
\end{equation}
We refer to these two linear operators as the positive- and negative-drift branches, respectively.

Feller's scale and speed integrals classify the endpoints of a fixed linear diffusion \cite{Feller1952,KarlinTaylor}. Under \eqref{eq:asymptotic} and \eqref{eq:parameter}, zero is an entrance boundary for the diffusion generated by $\mathcal L_+$ and an exit boundary for the diffusion generated by $\mathcal L_-$; see Proposition~\ref{prop:feller}. These entrance and exit types refer throughout to the Feller classification of the fixed-control linear diffusions at zero. The two linear classifications alone do not determine uniqueness for the original nonlinear initial-value problem.

For the linear theory of degenerate second-order equations, see \cite{OleinikRadkevich}; for viscosity comparison and the doubling-of-variables method, see \cite{Lions1983II,Ishii1989,IshiiLions1990,CIL1992}. For degenerate or singular HJB equations, Amadori \cite[Theorem~4]{Amadori2007} and Castorina, Cesaroni and Rossi \cite{CastorinaCesaroniRossi2016} establish comparison using, respectively, divergent endpoint barrier conditions or quantitative inward conditions that hold uniformly over all control parameters. Growth control on unbounded domains is also treated in \cite{Ishii1984,DaLioLey2006,KoikeLey2011}. The positive- and negative-drift linear operators considered here cannot both satisfy these uniform endpoint conditions. This raises the question of whether local structure in the solution class can compensate for their failure.

We impose nondecreasingness near zero only on the subsolution and establish comparison without a boundary condition at zero, subject to suitable growth conditions. We also construct distinct bounded continuous solutions with the same zero initial data, showing that uniqueness can fail when this local restriction is removed. Together, these results describe how local structure in the solution class changes the boundary information required within the same degeneracy regime. We first state the complete assumptions and main results, and then compare the relevant hypotheses with the closest existing results and specify the scope of the paper.

\subsection{Assumptions and main results}
\subsubsection{Coefficients, growth conditions, and the monotone class}
Write \(E_T=[0,T)\times(0,\infty)\). The equation is considered in the interior \(Q_T\), and initial data are prescribed on \(\{0\}\times(0,\infty)\). The point \(x=0\) is excluded from the region where the viscosity inequalities in this section are tested. We write $\USC$ and $\LSC$ for the upper and lower semicontinuous function classes. The comparison theorem uses the following assumptions.

\begin{enumerate}[label={\bfseries(H\arabic*)},leftmargin=3em]
 \item \(a(x),b(x)>0\) for every \(x>0\), and \eqref{eq:asymptotic} and \eqref{eq:parameter} hold.
 \item \(a,b\) are locally Lipschitz on \((0,\infty)\).
 \item There exist \(C_a,C_b>0\) such that
 \begin{equation}\label{eq:coefficient-growth}
 a(x)\le C_a(1+x^2),\qquad b(x)\le C_b(1+x),\qquad x\ge1.
 \end{equation}
 \item For every \(S\in(0,T)\), there exists \(K_S>0\) such that the comparison functions \(\underline u,\overline u\) satisfy
 \[
 |\underline u(t,x)|+|\overline u(t,x)|\le K_S,
 \qquad 0\le t\le S,\quad 0<x\le1.
 \]
 \item For every \(S\in(0,T)\), there exist \(C_S>0,p_S\ge0\) such that
 \[
 |\underline u(t,x)|+|\overline u(t,x)|\le C_S(1+x^{p_S}),
 \qquad 0\le t\le S,\quad x\ge1.
 \]
 \item For every \(S\in(0,T)\), there exists \(r_S>0\) such that the subsolution \(\underline u\) satisfies
 \begin{equation}\label{eq:uniform-monotonicity}
 \underline u(t,x_1)\le \underline u(t,x_2),\qquad
 0<t\le S,\quad 0<x_1<x_2<r_S.
 \end{equation}
\end{enumerate}

Interior subsolutions and supersolutions are understood through the standard $C^{1,2}$ contact tests; see Definition~\ref{def:viscosity}. Semicontinuity below is joint on $E_T$, including the initial surface. No continuous extension to zero is required.
\begin{theorem}[Comparison principle]\label{thm:comparison}
Assume (H1)--(H3), and let \(\underline u\in\USC(E_T)\) and \(\overline u\in\LSC(E_T)\) be, respectively, a locally bounded viscosity subsolution and supersolution of \eqref{eq:main} in \(Q_T\). Suppose that \(\underline u,\overline u\) satisfy (H4)--(H5), that the subsolution \(\underline u\) satisfies (H6), and that
\begin{equation}\label{eq:initial-order}
 \underline u(0,x)\le \overline u(0,x),\qquad x>0.
\end{equation}
Then \(\underline u\le \overline u\) on \(E_T\). Neither boundary values nor a viscosity boundary inequality need be prescribed at \(x=0\).
\end{theorem}
\begin{corollary}[Uniqueness in the monotone class]\label{cor:unique}
Under (H1)--(H3), there is at most one continuous viscosity solution satisfying (H4)--(H6) with prescribed initial data. If \(\underline u\) is such a solution and \(w\) is any other continuous viscosity solution with the same initial data satisfying (H4)--(H5), then \(\underline u\le w\). Thus a monotone solution, whenever it exists, is the minimal solution in this larger growth class.
\end{corollary}
The subsolution and supersolution play different roles in comparison. A supersolution of the original equation satisfies both linear supersolution inequalities associated with $\mathcal L_+$ and $\mathcal L_-$. For the subsolution, local nondecreasingness near zero makes upper contact slopes nonnegative and hence yields the viscosity subsolution inequality $u_t-\mathcal L_+u\le0$ in that neighborhood. The logarithmic barrier satisfies
\[
\mathcal L_+(-\log x)=\frac{a(x)}{x^2}-\frac{b(x)}x<0
\qquad\text{for all sufficiently small }x>0,
\]
because $a(x)/(xb(x))\to0$. A polynomial penalty of higher order than the growth of the solutions is used at infinity. Thus (H6) allows upper contact tests near zero to use the positive-drift linear operator $\mathcal L_+$. This branch selection takes place at the level of contact tests; the original nonlinear equation continues to hold throughout $Q_T$.

\begin{theorem}[Failure of comparison without the monotone structure]\label{ce:nonuniqueness}
For every set of parameters satisfying \eqref{eq:parameter} and every $A_0,B_0>0$, there exist coefficients $a,b$ that are smooth and strictly positive in the interior, equal to $A_0x^\alpha,B_0x^\beta$ near zero, and equal to positive constants near infinity, for which the zero initial-value problem
\begin{equation}\label{ce:zeroproblem}
 \begin{cases}
 u_t-a(x)u_{xx}-b(x)|u_x|=0,&t>0,\ x>0,\\
 u(0,x)=0,&x>0,
 \end{cases}
\end{equation}
has at least two distinct bounded continuous viscosity solutions when no boundary condition is imposed at zero. Both solutions are classical in the interior and tend to zero at infinity uniformly on every finite time interval. One solution is identically zero; the other is $W(t,x)=\E_x[q(t-\tau_0)\mathbf1_{\{\tau_0<t\}}]$, where $q(t)=1-e^{-t}$ and $\tau_0$ is the first hitting time of zero for the diffusion generated by $\mathcal L_-$. At every positive time, the second solution fails to be nondecreasing on any neighborhood of zero of positive length.
\end{theorem}
Both solutions are continuous at the initial corner and tend to zero at infinity uniformly on finite time intervals, but their traces at zero differ. Nonuniqueness arises because the linear diffusion generated by $\mathcal L_-$ transmits boundary data at zero to the interior.

Boundedness near zero, (H4), and the growth condition at infinity, (H5), can also be combined as
\begin{equation}\label{eq:combined-growth}
 |\underline u(t,x)|+|\overline u(t,x)|\le \widetilde C_S(1+x^{p_S}),
 \qquad 0\le t\le S,\quad x>0.
\end{equation}
Assumption (H3) controls infinity. Under these bounds on the coefficients, \(p_S\) may be any finite nonnegative exponent.

The radius \(r_S\) in (H6) is chosen uniformly over the time strip \((0,S]\), so that contact points and their time neighborhoods lie in the same spatial monotonicity region. This condition is imposed only on the subsolution.

\begin{remark}[Local structure and boundary values]
Within the solution class satisfying (H6), comparison follows from the interior equation and initial data alone. Nondecreasingness near zero selects the boundary behavior. When this restriction is removed, the counterexample in Section~\ref{sec:counter} gives distinct bounded solutions with the same initial data.
\end{remark}

\subsection{Comparison with existing results and scope}
\subsubsection{Endpoint conditions and restrictions on the solution class}
Condition (2.5) in Amadori \cite[Theorem~4]{Amadori2007}, specialized to the one-dimensional half-line, requires the expression
\begin{equation}\label{eq:amadori-endpoint}
 \frac1x-\frac{\mu(x,\vartheta)}{a(x)}
\end{equation}
to have an upper bound near zero that is uniform over all control parameters $\vartheta$, where $\mu$ is the controlled drift and $a$ is the second-order coefficient. Here $\mu(x,\vartheta)=\vartheta b(x)$, and the two extremal parameters give
\[
 \frac1x-\frac{b(x)}{a(x)}\longrightarrow-\infty,
 \qquad
 \frac1x+\frac{b(x)}{a(x)}\longrightarrow+\infty.
\]
Thus the fixed parameter $\vartheta=1$ satisfies the required near-zero upper bound, whereas $\vartheta=-1$ violates it. This barrier condition, uniform over all controls, cannot therefore be applied directly.

Condition (11) of Castorina, Cesaroni and Rossi \cite{CastorinaCesaroniRossi2016} imposes a quantitative inward condition on every control parameter, and their Lemma~4.1 gives comparison for the corresponding smooth subsolutions and supersolutions. Bardi, Cesaroni and Rossi \cite{BardiCesaroniRossi2016} distinguish weak invariance arising from the existence of an inward control from the case in which all controls satisfy an inward condition. Our comparison hypotheses differ from these settings: when the above uniform endpoint conditions fail, Theorem~\ref{thm:comparison} obtains comparison between semicontinuous subsolutions and supersolutions by imposing local nondecreasingness (H6) only on the subsolution. No monotonicity of the supersolution is required. Theorem~\ref{ce:nonuniqueness} constructs nonunique solutions under the same parameter and growth requirements, showing that the restriction on the solution class affects whether the interior equation and initial data determine the solution.

\subsubsection{Growth, parameter restrictions, and organization of the proofs}
The statement of Amadori \cite[Theorem~4]{Amadori2007} uses subquadratic growth at infinity; Remark~2 there also explains how polynomial growth can be treated under suitable conditions at infinity. Under the coefficient bounds (H3), we handle arbitrary finite polynomial growth using a polynomial penalty of higher order than that of the solutions. Boundedness near zero (H4) and local monotonicity (H6) serve different purposes in localization at zero.

We use the sign convention $u_t-\sup_\vartheta\mathcal L_\vartheta u=0$, where $\vartheta\in[-1,1]$. Setting $z=-u$ gives $z_t+\sup_\vartheta(-\mathcal L_\vartheta z)=0$ and interchanges subsolutions and supersolutions. The theorem does not cover the critical line $\alpha=\beta+1$: for exact powers, $\mathcal L_+(-\log x)=(A_0-B_0)x^{\beta-1}$, so the exponents alone no longer determine the sign of the barrier. Solutions unbounded at zero, or coefficients growing faster at infinity, require additional barrier estimates.

Section~\ref{sec:framework} gives preliminary results and computes the Feller classification at zero of the fixed linear diffusions. Section~\ref{sec:comparison} proves comparison and minimality, and Section~\ref{sec:counter} constructs the nonuniqueness example. Section~\ref{sec:explicit} supplements these results with the Laplace transform of the first hitting time of zero for the negative-drift linear diffusion and a Kummer-function representation when the diffusion exponent is two.

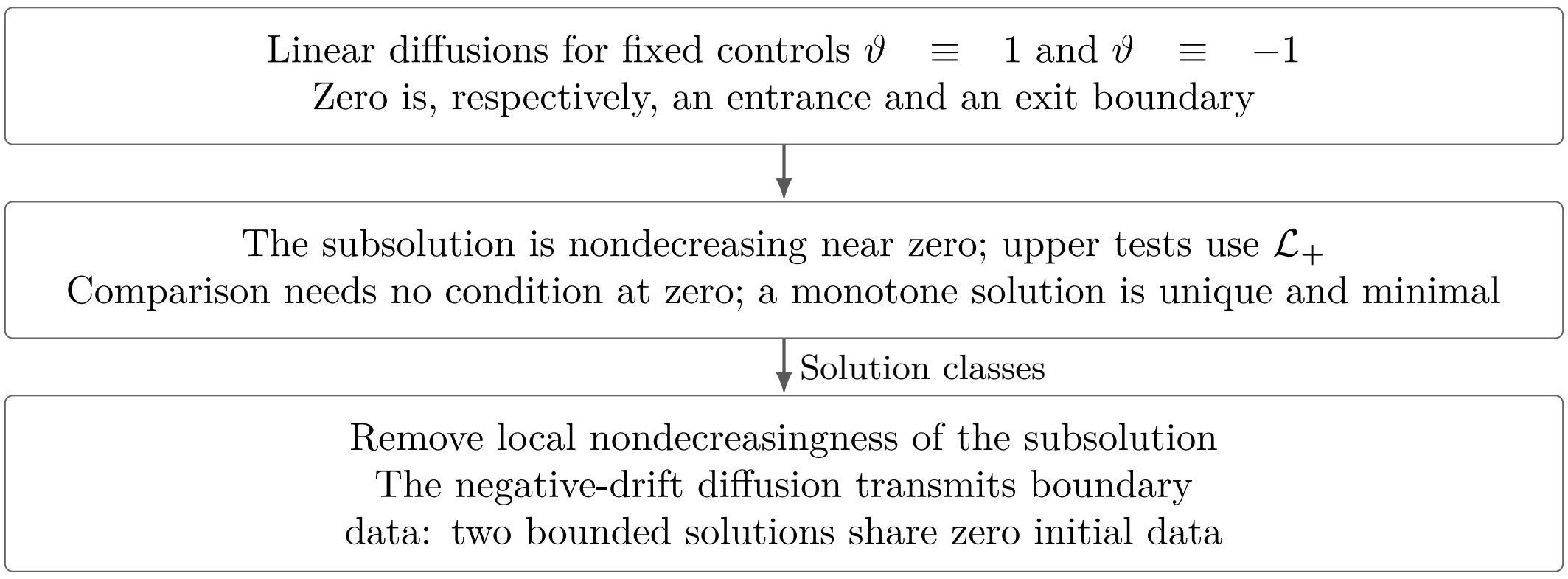
\begin{figure}[H]
\centering
\begin{tikzpicture}[node distance=5mm]
\node[resultbox] (a) {Linear diffusions for fixed controls $\vartheta\equiv1$ and $\vartheta\equiv-1$\\
Zero is, respectively, an entrance and an exit boundary};
\node[resultbox,below=of a] (b) {The subsolution is nondecreasing near zero; upper tests use $\mathcal L_+$\\
Comparison needs no condition at zero; a monotone solution is unique and minimal};
\node[resultbox,below=of b] (c) {Remove local nondecreasingness of the subsolution\\
The negative-drift diffusion transmits boundary data: two bounded solutions share zero initial data};
\draw[resultarrow] (a)--(b);
\draw[resultarrow] (b)--node[right,font=\footnotesize]{Solution classes}(c);
\end{tikzpicture}
\caption{Boundary information in the locally monotone and unrestricted solution classes.}\label{fig:results}
\end{figure}

\section{Preliminaries and endpoint classification of the linear diffusions}\label{sec:framework}

\subsection{Interior viscosity solutions}
\begin{definition}[Interior viscosity subsolutions and supersolutions]\label{def:viscosity}
Let \(\underline u\in\USC(E_T)\) be locally bounded. It is a viscosity subsolution of \eqref{eq:main} if, for every \((t_0,x_0)\in Q_T\) and \(\phi\in C^{1,2}\) such that \(\underline u-\phi\) has a local maximum at \((t_0,x_0)\),
\begin{equation}\label{eq:subsolution}
 \phi_t(t_0,x_0)-a(x_0)\phi_{xx}(t_0,x_0)
       -b(x_0)|\phi_x(t_0,x_0)|\le0.
\end{equation}
We then say that \(\phi\) touches \(\underline u\) from above. Similarly, a locally bounded function \(\overline u\in\LSC(E_T)\) is a viscosity supersolution if, for every \((t_0,x_0)\in Q_T\) and \(\phi\in C^{1,2}\) such that \(\overline u-\phi\) has a local minimum at \((t_0,x_0)\),
\begin{equation}\label{eq:supersolution}
 \phi_t(t_0,x_0)-a(x_0)\phi_{xx}(t_0,x_0)
       -b(x_0)|\phi_x(t_0,x_0)|\ge0.
\end{equation}
In this case, \(\phi\) touches \(\overline u\) from below. A continuous function that is both a viscosity subsolution and a viscosity supersolution is a viscosity solution. For a function not assumed continuous, one may instead require its upper and lower semicontinuous envelopes to be a subsolution and a supersolution, respectively.
\end{definition}

For the initial condition \eqref{eq:initial}, subsolutions and supersolutions satisfy, respectively,
\begin{equation*}\label{eq:initial-inequalities}
 \underline u(0,x)\le g(x),\qquad \overline u(0,x)\ge g(x),\qquad x>0.
\end{equation*}
Here \(\underline u,\overline u\) are jointly semicontinuous on \(E_T\), which includes the initial surface. For general locally bounded functions, their semicontinuous envelopes are used in these initial inequalities. Since the spatial contact points in the doubling argument vary with time, semicontinuity at the initial surface must control the time and space variables jointly. The initial information used in the comparison theorem is \(\underline u(0,x)\le\overline u(0,x)\).

\subsection{Linear diffusions under fixed controls}
In the representation \eqref{eq:control-sup}, the supremum is attained at \(\vartheta=1\) when the spatial test slope \(q\ge0\), and at \(\vartheta=-1\) when \(q\le0\). When \(q=0\), every control parameter gives the same value. These two extremal parameters correspond to the linear operators \(\mathcal L_\pm\) in \eqref{eq:branches}. The associated interior controlled diffusion is
\begin{equation}\label{eq:controlled-sde}
 \mathrm dX_s=\vartheta_s b(X_s)\mathrm ds+\sqrt{2a(X_s)}\mathrm dB_s,
 \qquad |\vartheta_s|\le1,
\end{equation}
where \(B\) is a standard Brownian motion and \(\vartheta\) is an admissible control taking values in \([-1,1]\). Fixing \(\vartheta_s\equiv1\) and \(\vartheta_s\equiv-1\) gives the two linear diffusions generated by \(\mathcal L_+\) and \(\mathcal L_-\), respectively. Their Feller classifications at zero are given in Proposition~\ref{prop:feller}.

\subsection{Semicontinuous envelopes and parabolic semijets}
For a locally bounded function \(w\) on \(E_T\), define its semicontinuous envelopes relative to \(E_T\) by
\begin{equation}\label{eq:envelopes}
 \begin{aligned}
 w^*(t,x)&=\lim_{\eta\downarrow0}
 \sup\{w(s,y):(s,y)\in E_T,\ |s-t|+|y-x|<\eta\},\\
 w_*(t,x)&=\lim_{\eta\downarrow0}
 \inf\{w(s,y):(s,y)\in E_T,\ |s-t|+|y-x|<\eta\}.
 \end{aligned}
\end{equation}
Then \(w_*\le w\le w^*\). At the initial surface, these limits allow both time and space to vary.

For the second-order parabolic maximum principle, let \(\mathcal P^{2,+}u(t,x)\) denote the set of triples \((p,q,X)\in\R^3\) arising as the time derivative and the first and second spatial derivatives of a \(C^{1,2}\) upper test at \((t,x)\). The parabolic subjet is defined by
\[
 \mathcal P^{2,-}u(t,x)=-\mathcal P^{2,+}(-u)(t,x).
\]
Equivalently, a superjet gives the local expansion
\[
 u(s,y)\le u(t,x)+p(s-t)+q(y-x)
 +\tfrac12X(y-x)^2+o(|s-t|+|y-x|^2).
\]
The closed superjet \(\overline{\mathcal P}^{2,+}u(t,x)\) consists of limits \((p_n,q_n,X_n)\to(p,q,X)\) of superjet elements at interior points \((t_n,x_n)\to(t,x)\), with \(u(t_n,x_n)\to u(t,x)\). The closed subjet is defined similarly.

By continuity of the operator, Definition~\ref{def:viscosity} is equivalent to requiring
\begin{equation}\label{eq:jet-sub}
 p-a(x)X-b(x)|q|\le0
\end{equation}
for every closed superjet element, and the reverse inequality for every closed subjet element. This formulation and the parabolic doubling lemma used below follow the standard framework of \cite{CIL1992}.

\begin{lemma}[Contact slopes of monotone functions]\label{lem:slope}
Let \(f\) be nondecreasing on an open interval \(I\), and let \(x_0\in I\). If \(\psi\in C^1(I)\) touches \(f\) from above or below at \(x_0\), then \(\psi'(x_0)\ge0\).
\end{lemma}
\begin{proof}
For an upper test and sufficiently small \(h>0\),
\[
 0\le f(x_0+h)-f(x_0)
 \le\psi(x_0+h)-\psi(x_0).
\]
Divide by \(h\) and let \(h\downarrow0\). For a lower test and \(h<0\),
\(\psi(x_0+h)-\psi(x_0)\le f(x_0+h)-f(x_0)\le0\).
Divide by the negative number \(h\) and let \(h\uparrow0\).
\end{proof}

Thus, for a spatially nondecreasing continuous viscosity solution, every interior contact test has a nonnegative spatial slope, and the equation in that region can be written as \(u_t-\cL_+u=0\). The operator structure also explains why restricting the subsolution suffices:
\[
 p-a(x)X-b(x)|q|
 =\min\{p-a(x)X-b(x)q,\ p-a(x)X+b(x)q\}.
\]
A supersolution of the original equation satisfies the linear supersolution inequalities associated with both \(\mathcal L_+\) and \(\mathcal L_-\). For a subsolution, local nondecreasingness near zero gives nonnegative spatial slopes at upper contacts, yielding the viscosity subsolution inequality \(u_t-\mathcal L_+u\le0\) in that neighborhood. Outside the monotone neighborhood, the subsolution can have negative contact slopes, so comparison on the whole half-line still requires nonlinear interior estimates and localization at both endpoints. Assumption (H6) therefore needs to be imposed only on the subsolution.

\subsection{Feller classification of the two fixed linear diffusions}
Under (H1)--(H2), we compute the Feller classifications at zero of the linear diffusions generated by \(\mathcal L_\pm\), using the classical scale and speed integrals \cite{Feller1952,KarlinTaylor}. For a one-dimensional diffusion generator \(a\partial_{xx}+\mu\partial_x\), scale and speed densities can be chosen as
\[
 s'(x)=\exp\!\left(-\int^x\frac{\mu(y)}{a(y)}\,dy\right),
 \qquad m'(x)=\frac1{a(x)s'(x)}.
\]
Additive constants in the scale and speed functions do not affect the classification. Denote these functions by \(S,M\), and interpret the following as extended integrals:
\begin{equation}\label{eq:feller-integrals}
 \Sigma_0=\int_0^r[S(x)-S(0)]m'(x)\,dx,
 \qquad
 N_0=\int_0^r[M(x)-M(0)]s'(x)\,dx.
\end{equation}
If \(S(0)=-\infty\), then \(\Sigma_0=\infty\); if \(M(0)=-\infty\), then \(N_0=\infty\). When \(M(0)\) is finite, Fubini's theorem also gives
\begin{equation}\label{eq:N-fubini}
 N_0=\int_0^r[S(r)-S(x)]m'(x)\,dx.
\end{equation}
An entrance boundary has \(\Sigma_0=\infty,N_0<\infty\), whereas an exit boundary has \(\Sigma_0<\infty,N_0=\infty\).

\begin{proposition}[Types of the two fixed linear diffusions at zero]\label{prop:feller}
Suppose that \(a,b\) satisfy (H1)--(H2). Zero is an entrance boundary for the linear diffusion generated by \(\mathcal L_+\) and an exit boundary for the linear diffusion generated by \(\mathcal L_-\).
\end{proposition}
\begin{proof}
Fix a sufficiently small \(r>0\), and set
\begin{equation}\label{eq:asymptotic-scale-phase}
 \nu=\alpha-\beta>1,\qquad c_0=\frac{B_0}{A_0},\qquad
 R(x)=\int_x^r\frac{b(z)}{a(z)}\,dz.
\end{equation}
By (H1)--(H2), \(R\in C^1((0,r])\) and
\[
 -R'(x)\sim c_0x^{-\nu},\qquad
 R(x)\sim\frac{c_0}{\nu-1}x^{1-\nu}\longrightarrow+\infty.
\]
The scale and speed densities of the two linear diffusions can be chosen as
\begin{equation}\label{eq:scale-speed}
 s_+'(x)=e^{R(x)},\quad m_+'(x)=\frac{e^{-R(x)}}{a(x)},\qquad
 s_-'(x)=e^{-R(x)},\quad m_-'(x)=\frac{e^{R(x)}}{a(x)}.
\end{equation}
We retain the exact integral \(R\), rather than substitute its asymptotic expression into the exponent and assert asymptotic equivalence.

For each fixed \(\lambda\in\mathbb R\), the integrals needed for classification satisfy
\begin{align}
 \int_x^r z^\lambda e^{R(z)}\,dz
 &\sim c_0^{-1}x^{\lambda+\nu}e^{R(x)},\label{eq:laplace-plus}\\
 \int_0^x z^\lambda e^{-R(z)}\,dz
 &\sim c_0^{-1}x^{\lambda+\nu}e^{-R(x)}.\label{eq:laplace-minus}
\end{align}
Indeed, \(e^{R(x)}\) diverges faster than every negative power, and \(e^{-R(x)}\) tends to zero faster than every positive power. Differentiating the proposed leading terms gives
\[
 \begin{aligned}
 \frac{d}{dx}\bigl(c_0^{-1}x^{\lambda+\nu}e^{R(x)}\bigr)
 &=x^\lambda e^{R(x)}
 \left[\frac{\lambda+\nu}{c_0}x^{\nu-1}
       -\frac{x^\nu b(x)}{c_0a(x)}\right],\\
 \frac{d}{dx}\bigl(c_0^{-1}x^{\lambda+\nu}e^{-R(x)}\bigr)
 &=x^\lambda e^{-R(x)}
 \left[\frac{\lambda+\nu}{c_0}x^{\nu-1}
       +\frac{x^\nu b(x)}{c_0a(x)}\right].
 \end{aligned}
\]
The expressions in brackets tend to \(-1\) and \(1\), respectively, so both claims follow from L'H\^opital's rule. This calculation uses only the asymptotics of \(b/a\), without any derivative asymptotics for \(a,b\).

For the diffusion generated by \(\mathcal L_+\), we have \(\int_0^r e^{R(x)}\,dx=\infty\), hence \(S_+(0)=-\infty\) and \(\Sigma_0^+=\infty\). On the other hand, \(e^{-R(x)}/a(x)\) is integrable at zero, so \(M_+(0)\) is finite. Substituting \eqref{eq:laplace-plus} with \(\lambda=0\) into \eqref{eq:N-fubini}, the integrand satisfies
\[
 [S_+(r)-S_+(x)]m_+'(x)
 \sim\frac{x^\nu}{c_0a(x)}
 \sim\frac1{B_0}x^{-\beta}.
\]
Since \(\beta<1\), it follows that \(N_0^+<\infty\), and zero is an entrance boundary for this linear diffusion.

For the diffusion generated by \(\mathcal L_-\), the total scale mass is finite and the total speed mass diverges at zero. Thus \(S_-(0)\) is finite and \(N_0^-=\infty\). Substituting \eqref{eq:laplace-minus} with \(\lambda=0\) into \(\Sigma_0^-\) similarly gives
\[
 [S_-(x)-S_-(0)]m_-'(x)
 \sim\frac{x^\nu}{c_0a(x)}
 \sim\frac1{B_0}x^{-\beta}.
\]
Consequently, \(\Sigma_0^-<\infty\), and zero is an exit boundary for this linear diffusion.
\end{proof}

\begin{remark}[The objects being classified]
Proposition~\ref{prop:feller} describes the Feller classifications at zero of the linear diffusions obtained by fixing \(\vartheta\equiv\pm1\). The boundary information required by the original HJB equation is characterized by Theorem~\ref{thm:comparison} and the nonuniqueness construction in Theorem~\ref{ce:nonuniqueness}. Local nondecreasingness near zero makes the subsolution satisfy the linear inequality associated with \(\mathcal L_+\) in upper contact tests. The diffusion generated by \(\mathcal L_-\) is used to construct a solution with a different trace at zero.
\end{remark}

\section{Comparison without a boundary condition at zero}\label{sec:comparison}

\subsection{Penalties at both endpoints}

Theorem~\ref{thm:comparison} states the comparison result; this section supplies its proof.

The proof controls zero and infinity separately. Boundedness near zero allows the penalty \(-\log x\) to keep the maximizers in the interior. Under the positive-drift linear operator \(\mathcal L_+\), this function satisfies
\[
 \cL_+(-\log x)=\frac{a(x)}{x^2}-\frac{b(x)}x.
\]
Since \(\alpha>\beta+1\), the positive-drift term dominates in this expression, which is eventually nonpositive. At infinity we use a polynomial penalty of higher order than the growth of the solutions. After smoothly joining the two penalties, exponential discounting in time absorbs the finite errors in the intermediate and far regions. For divergent boundary barriers combined with interior comparison, see \cite{Amadori2007,BardiCesaroniRossi2016,CastorinaCesaroniRossi2016}. Near zero, (H6) gives nonnegative spatial slopes at upper contacts, allowing us to use the linear subsolution inequality associated with \(\mathcal L_+\) and retain the negative first-order term above.

\begin{lemma}[A Lyapunov function for both endpoints]\label{lem:lyapunov}
Fix \(S<T\) and \(m>\max\{p_S,1\}\). There exist \(P\in C^2((0,\infty))\), \(r\in(0,r_S/2)\), \(C_P\ge0\), and a constant \(C_0\) such that
\begin{align}
 &P\ge1,\qquad \lim_{x\downarrow0}P(x)=\lim_{x\to\infty}P(x)=\infty,\label{eq:P-coercive}\\
 &P(x)=-\log x+C_0\quad(0<x<2r),\qquad
 P(x)=1+x^m\quad\text{for sufficiently large }x,\label{eq:P-ends}\\
 &a(x)P''(x)+b(x)P'(x)\le0\quad(0<x<2r),\label{eq:P-near}\\
 &a(x)P''(x)+b(x)|P'(x)|\le C_PP(x)\quad(x\ge r).\label{eq:P-far}
\end{align}
\end{lemma}

\begin{proof}
By (H1),
\begin{equation}\label{eq:ratio-limit}
 \frac{a(x)}{xb(x)}\sim\frac{A_0}{B_0}x^{\alpha-\beta-1}\longrightarrow0.
\end{equation}
Choose \(2r<\min\{r_S,1\}\) so that \(a(x)\le xb(x)\) on \((0,2r)\). A smooth cutoff joins \(-\log x+C_0\) near zero to \(1+x^m\) at infinity. Taking \(C_0\) sufficiently large and adjusting positive constants on the compact transition region gives \(P\ge1\). Equivalently, use a smooth convex combination of the two positive functions with weights in \([0,1]\). Near zero,
\[
 aP''+bP'=a/x^2-b/x\le0.
\]
At infinity, (H3) gives \(aP''+b|P'|=O(x^m)\). On the remaining compact interval all terms are continuous and \(P\ge1\), so increasing \(C_P\) proves \eqref{eq:P-far}.
\end{proof}

\subsection{Compactness and limits of doubled maximizers}

Suppose, to obtain a contradiction, that \(\underline u(t_*,x_*)>\overline u(t_*,x_*)\) at some \((t_*,x_*)\in Q_T\). Choose \(t_*<S<T\), fix \(P,r,C_P\) from Lemma~\ref{lem:lyapunov}, and take \(\Lambda>C_P\). Set
\begin{equation}\label{eq:discount}
 \underline U(t,x)=e^{-\Lambda t}\underline u(t,x),\qquad \overline U(t,x)=e^{-\Lambda t}\overline u(t,x).
\end{equation}
Transferring test functions and using the degree-one homogeneity of the Hamiltonian in the gradient shows that \(\underline U,\overline U\) are, respectively, a subsolution and a supersolution of
\begin{equation}\label{eq:proper}
 z_t+\Lambda z-a(x)z_{xx}-b(x)|z_x|=0.
\end{equation}

For sufficiently small \(\rho>0\), set
\begin{equation}\label{eq:strictification}
 \underline U^\rho(t,x)=\underline U(t,x)-\frac{\rho}{S-t},\qquad 0\le t<S,
\end{equation}
so that \(\underline U^\rho(t_*,x_*)>\overline U(t_*,x_*)\). Then \(\underline U^\rho\) satisfies the strict subsolution inequality
\begin{equation}\label{eq:strict-sub}
 z_t+\Lambda z-a z_{xx}-b|z_x|\le-R_\rho(t),
 \qquad R_\rho(t)=\frac{\rho}{(S-t)^2}+\frac{\Lambda\rho}{S-t}>0.
\end{equation}
This follows directly by adding \(\rho/(S-t)\) to the test function. Both \eqref{eq:discount} and \eqref{eq:strictification} preserve spatial monotonicity.

Fix a sufficiently small \(\delta>0\) such that
\begin{equation}\label{eq:diagonal-max}
 M_\delta:=\max_{0\le t<S,\ x>0}
 \{\underline U^\rho(t,x)-\overline U(t,x)-2\delta P(x)\}>0.
\end{equation}
For \(0<\varepsilon\le1\), define
\begin{equation}\label{eq:doubled-function}
 \Phi_\varepsilon(t,x,y)=\underline U^\rho(t,x)-\overline U(t,y)
 -\frac{(x-y)^2}{2\varepsilon}-\delta\{P(x)+P(y)\},
\end{equation}
and denote its maximum by \(M_\varepsilon\), attained at \((t_\varepsilon,x_\varepsilon,y_\varepsilon)\). The next lemma also justifies attainment.

\begin{lemma}[The doubling limit with a fixed boundary penalty]\label{lem:doubling}
All these maximizers belong to \([0,S-\eta]\times K\times K\), independently of \(\varepsilon\in(0,1]\), for some \(\eta>0\) and \(K\Subset(0,\infty)\). Along any convergent subsequence, write
\begin{equation}\label{eq:contact-limit}
 (t_\varepsilon,x_\varepsilon,y_\varepsilon)\to(t_0,z,z),
 \qquad t_0>0,
\end{equation}
and
\begin{align}
 &\frac{|x_\varepsilon-y_\varepsilon|^2}{\varepsilon}\to0,
 \qquad M_\varepsilon\to M_\delta,\label{eq:penalty-zero}\\
 &\underline U^\rho(t_\varepsilon,x_\varepsilon)-\overline U(t_\varepsilon,y_\varepsilon)
 \to M_\delta+2\delta P(z).\label{eq:value-limit}
\end{align}
\end{lemma}

\begin{proof}
By (H4)--(H5), there is \(C>0\) such that
\[
 \Phi_\varepsilon(t,x,y)
 \le C(1+x^{p_S}+y^{p_S})-\delta P(x)-\delta P(y)-\frac{\rho}{S-t}.
\]
Since \(m>p_S\), each single-variable expression on the right tends to \(-\infty\) at zero and infinity and is bounded above on the half-line. On the diagonal, \(M_\varepsilon\ge M_\delta>0\). Thus neither spatial variable in a maximizing sequence can approach an endpoint, and time cannot approach \(S\). Upper semicontinuity then gives attainment on the remaining compact set and yields uniform \(K,\eta\).

The function values are bounded on this compact set, so \(|x_\varepsilon-y_\varepsilon|^2/\varepsilon\) is bounded and every limit point has \(x=y=z\). Along a convergent subsequence, let \(\ell\ge0\) be a limit of \(|x_\varepsilon-y_\varepsilon|^2/(2\varepsilon)\). Semicontinuity gives
\[
 \limsup_{\varepsilon\downarrow0}M_\varepsilon
 \le \underline U^\rho(t_0,z)-\overline U(t_0,z)-2\delta P(z)-\ell
 \le M_\delta-\ell.
\]
Together with \(M_\varepsilon\ge M_\delta\), this gives \(\ell=0\), \(M_\varepsilon\to M_\delta\), and equality of the diagonal expression to \(M_\delta\) at \((t_0,z)\). The argument applies to every convergent subsequence, proving \eqref{eq:penalty-zero}. Equation~\eqref{eq:value-limit} follows from \eqref{eq:doubled-function}.

Finally, if \(t_0=0\), joint semicontinuity and \eqref{eq:initial-order} imply
\[
 M_\delta\le \underline U^\rho(0,z)-\overline U(0,z)-2\delta P(z)
 \le-\frac\rho S-2\delta P(z)<0,
\]
a contradiction. Hence \(t_0>0\).
\end{proof}

\subsection{Ishii's matrix estimate and first-order estimates}

Work along a convergent subsequence from Lemma~\ref{lem:doubling}, omitting the subsequence notation. Write
\begin{equation}\label{eq:contact-gradients}
 q_\varepsilon=\frac{x_\varepsilon-y_\varepsilon}{\varepsilon},\qquad
 q_1=q_\varepsilon+\delta P'(x_\varepsilon),\qquad
 q_2=q_\varepsilon-\delta P'(y_\varepsilon).
\end{equation}
The spatial Hessian of the penalty is
\begin{equation}\label{eq:matrix-A}
 A_\varepsilon=\frac1\varepsilon
 \begin{pmatrix}1&-1\\-1&1\end{pmatrix}
 +\delta\begin{pmatrix}P''(x_\varepsilon)&0\\0&P''(y_\varepsilon)\end{pmatrix}.
\end{equation}
Apply the parabolic Ishii lemma \cite{CIL1992} at the interior maximum, with matrix parameter \(\varepsilon\). It yields \(p_1,p_2,X,Y\) such that
\begin{equation}\label{eq:ishii-jets}
 \begin{aligned}
 (p_1,q_1,X)&\in\overline{\mathcal P}^{2,+}\underline U^\rho(t_\varepsilon,x_\varepsilon),\\
 (p_2,q_2,Y)&\in\overline{\mathcal P}^{2,-}\overline U(t_\varepsilon,y_\varepsilon),
 \end{aligned}
 \qquad p_1-p_2=0,
\end{equation}
and
\begin{equation}\label{eq:ishii-upper}
 \begin{pmatrix}X&0\\0&-Y\end{pmatrix}
 \le A_\varepsilon+\varepsilon A_\varepsilon^2.
\end{equation}
The parabolic lemma is applied to \(\underline U^\rho\) and \(-\overline U\). Writing \(Z=-\overline U\), the time components of their superjets satisfy, respectively,
\[
 p\le-\Lambda \underline U^\rho+aX+b|q|-R_\rho,
 \qquad
 p\le-\Lambda Z+aX-b|q|.
\]
On the compact contact set these inequalities supply the required local upper bounds whenever the function values, spatial gradients, and second-order components are bounded. The parabolic theorem of sums with a common time variable therefore applies.

Subtracting the supersolution inequality from \eqref{eq:strict-sub} gives
\begin{equation}\label{eq:fundamental}
 \begin{aligned}
 &\Lambda\{\underline U^\rho(t_\varepsilon,x_\varepsilon)-\overline U(t_\varepsilon,y_\varepsilon)\}
       +R_\rho(t_\varepsilon)\\
 &\qquad\le a(x_\varepsilon)X-a(y_\varepsilon)Y
       +b(x_\varepsilon)|q_1|-b(y_\varepsilon)|q_2|.
 \end{aligned}
\end{equation}

\subsubsection{The second-order term and the matrix-square correction}

Set \(\sigma=\sqrt a\). By (H1)--(H2), \(a\) is Lipschitz on \(K\) and has a positive lower bound there, so \(\sigma\) is also Lipschitz on \(K\). Applying \eqref{eq:ishii-upper} to \(\xi=(\sigma(x_\varepsilon),\sigma(y_\varepsilon))^{\mathsf T}\) gives
\[
 a(x_\varepsilon)X-a(y_\varepsilon)Y
 \le\xi^{\mathsf T}A_\varepsilon\xi
       +\varepsilon|A_\varepsilon\xi|^2.
\]
Write \(J=\bigl(\begin{smallmatrix}1&-1\\-1&1\end{smallmatrix}\bigr)\) and
\(D_\varepsilon=\operatorname{diag}(P''(x_\varepsilon),P''(y_\varepsilon))\).
Since
\[
 |J\xi|^2=2|\sigma(x_\varepsilon)-\sigma(y_\varepsilon)|^2,
 \qquad |r+s|^2\le2|r|^2+2|s|^2,
\]
the full upper bound is
\begin{equation}\label{eq:second-order-bound}
 \begin{aligned}
 a(x_\varepsilon)X-a(y_\varepsilon)Y
 &\le\frac5\varepsilon
       |\sigma(x_\varepsilon)-\sigma(y_\varepsilon)|^2\\
 &\quad+\delta\{a(x_\varepsilon)P''(x_\varepsilon)
                  +a(y_\varepsilon)P''(y_\varepsilon)\}\\
 &\quad+2\varepsilon\delta^2
       \{a(x_\varepsilon)P''(x_\varepsilon)^2
          +a(y_\varepsilon)P''(y_\varepsilon)^2\}.
 \end{aligned}
\end{equation}
The first term tends to zero by \eqref{eq:penalty-zero}; the last tends to zero because \(K\) is fixed. Consequently,
\begin{equation}\label{eq:second-limit}
 \limsup_{\varepsilon\downarrow0}
 \{a(x_\varepsilon)X-a(y_\varepsilon)Y\}
 \le2\delta a(z)P''(z).
\end{equation}
Thus, with \(\delta\) and the interior compact set fixed, the error contributed by the matrix-square term vanishes.

\subsubsection{Drift-coefficient errors and branch selection near zero}

By (H2), there is \(L_K\) such that
\begin{equation}\label{eq:drift-error}
 |b(x_\varepsilon)-b(y_\varepsilon)|\,|q_\varepsilon|
 \le L_K\frac{|x_\varepsilon-y_\varepsilon|^2}{\varepsilon}\longrightarrow0.
\end{equation}
We estimate the absolute-value terms according to the location of the limiting contact point.

If \(z<r\), then \(x_\varepsilon\in(0,r_S)\) for small \(\varepsilon\). Fixing \(t_\varepsilon,y_\varepsilon\), the maximizing property gives the genuine spatial upper test
\[
 x\longmapsto\frac{(x-y_\varepsilon)^2}{2\varepsilon}+\delta P(x)+\text{constant}.
\]
By (H6) and Lemma~\ref{lem:slope}, its slope satisfies \(q_1\ge0\). No analogous assumption on \(q_2\) is needed, since \(-|q_2|\le-q_2\). Hence
\begin{equation}\label{eq:drift-selected}
 \begin{aligned}
 b(x_\varepsilon)|q_1|-b(y_\varepsilon)|q_2|
 &\le b(x_\varepsilon)q_1-b(y_\varepsilon)q_2\\
 &=[b(x_\varepsilon)-b(y_\varepsilon)]q_\varepsilon\\
 &\quad+\delta\{b(x_\varepsilon)P'(x_\varepsilon)
                 +b(y_\varepsilon)P'(y_\varepsilon)\}.
 \end{aligned}
\end{equation}
By \eqref{eq:drift-error}, the upper limit is at most \(2\delta b(z)P'(z)\). Since \(P'<0\) near zero, this preserves the favorable effect of inward drift on the boundary penalty.

If \(z\ge r\), use the triangle inequality without monotonicity to obtain
\begin{equation}\label{eq:drift-general}
 \begin{aligned}
 b(x_\varepsilon)|q_1|-b(y_\varepsilon)|q_2|
 &\le |b(x_\varepsilon)-b(y_\varepsilon)|\,|q_\varepsilon|\\
 &\quad+\delta\{b(x_\varepsilon)|P'(x_\varepsilon)|
                 +b(y_\varepsilon)|P'(y_\varepsilon)|\}.
 \end{aligned}
\end{equation}
Its upper limit is at most \(2\delta b(z)|P'(z)|\).

\subsection{Completion of comparison and uniqueness}

\begin{proof}[Proof of Theorem~\ref{thm:comparison}]
The positive parameters \(\rho,\delta\) in the contradiction argument are fixed. Letting only \(\varepsilon\downarrow0\) in \eqref{eq:fundamental}, equations \eqref{eq:value-limit} and \eqref{eq:second-limit} show that, if \(z<r\), the upper limit of the right-hand side is at most
\[
 2\delta\{a(z)P''(z)+b(z)P'(z)\}\le0;
\]
If \(z\ge r\), it is at most
\[
 2\delta\{a(z)P''(z)+b(z)|P'(z)|\}\le2\delta C_PP(z).
\]
Both cases give
\begin{equation}\label{eq:contradiction}
 \Lambda\{M_\delta+2\delta P(z)\}+R_\rho(t_0)
 \le2\delta C_PP(z).
\end{equation}
This contradicts \(\Lambda>C_P\), \(M_\delta>0\), \(P(z)\ge1\), and \(R_\rho(t_0)>0\). There is therefore no interior point with \(\underline u>\overline u\). Together with the initial ordering, this proves \(\underline u\le\overline u\) on \(E_T\).
\end{proof}

\begin{remark}[Order of limits and the monotone neighborhood]
The boundary penalty \(\delta\) is chosen small enough to ensure \(M_\delta>0\), and is then kept fixed. The fixed penalty keeps the contact points in a compact subset of the interior. Assumption (H6) places all relevant near-zero contacts at positive times in the same monotone neighborhood, ensuring \eqref{eq:drift-selected}. These two steps control the location and the slope of contact separately.
\end{remark}

We now prove Corollary~\ref{cor:unique} from the introduction.

\begin{proof}
Apply Theorem~\ref{thm:comparison} twice to two monotone solutions, interchanging their roles, to obtain uniqueness. For the second assertion, apply comparison once with subsolution \(\underline u\) and supersolution \(w\); monotonicity of \(w\) is unnecessary.
\end{proof}

\section{Nonuniqueness without monotone structure}\label{sec:counter}

We construct two different solutions with the same zero initial data to show the role of the subsolution's local nondecreasingness near zero in Theorem~\ref{thm:comparison}. Both solve the interior equation
\begin{equation}\label{ce:hjb}
 u_t-a(x)u_{xx}-b(x)|u_x|=0,
 \qquad t>0,\quad x>0.
\end{equation}
The construction uses the stopped linear diffusion generated by the negative-drift operator \(\mathcal L_-\) and a continuous input at zero compatible with the initial data. Compared with the hitting probability itself, this smooth temporal input also ensures continuity at the initial corner.

\subsection{Coefficients and stopped diffusion}

Fix
\begin{equation}\label{ce:parameters}
 A_0,B_0>0,\qquad 0\leq\beta<1,\qquad \alpha>\beta+1.
\end{equation}
Choose $\chi\in C^\infty([0,\infty))$ with $0\le\chi\le1$, $\chi=1$ on $[0,1]$, and $\chi=0$ on $[2,\infty)$, and fix $a_\infty,b_\infty>0$. Define
\begin{equation}\label{ce:coefficients}
 \begin{aligned}
 a(x)&=\chi(x)A_0x^\alpha+(1-\chi(x))a_\infty,\\
 b(x)&=\chi(x)B_0x^\beta+(1-\chi(x))b_\infty,
 \qquad x>0.
 \end{aligned}
\end{equation}
Then $a,b$ are smooth and strictly positive in $(0,\infty)$ and globally bounded. They are exact powers near zero and positive constants near infinity. Thus they satisfy the stated local regularity, power asymptotics, and growth assumptions. Write
\begin{equation}\label{ce:boundedcoeff}
 M_a=\sup_{x>0}a(x)<\infty,\qquad
 M_b=\sup_{x>0}b(x)<\infty,
 \qquad
 \cL_-f=af''-bf'.
\end{equation}

For each $x>0$, consider
\begin{equation}\label{ce:sde}
 dX_s^x=-b(X_s^x)\,ds+\sqrt{2a(X_s^x)}\,dB_s,
 \qquad X_0^x=x,
 \qquad s<\tau_0^x,
\end{equation}
where $B$ is a standard one-dimensional Brownian motion and $\tau_0^x$ is the first hitting time of zero, with $\tau_0^x=\infty$ if zero is never reached. Set $X_s^x=0$ after $\tau_0^x$ to obtain the absorbed stopped process. Equation~\eqref{ce:sde} is imposed on $s<\tau_0^x$; together with the absorbing continuation, it determines the entire process.

On every compact interior interval, $-b$ and $\sqrt{2a}$ are Lipschitz, giving local pathwise uniqueness and a strong solution. Global boundedness excludes finite-time explosion to infinity. Localization in $(\varepsilon,R)$, followed by $R\to\infty$ and $\varepsilon\downarrow0$, gives a unique stopped diffusion with the strong Markov property. For stopped diffusions and one-dimensional boundary theory, see \cite{KarlinTaylor,FlemingSoner}. We omit the superscript $x$ when unambiguous and write $\E_x,\Prob_x$ for expectation and probability from $x$.

\subsection{Hitting-time estimates near zero}

\begin{lemma}\label{ce:hit}
Take $0<r<1$ and set
\[
 f(x)=x^{1-\beta},\qquad
 c_0=(1-\beta)B_0>0,\qquad
 \tau_r=\inf\{s\geq0:X_s=r\}.
\]
For $0<x<r$,
\begin{equation}\label{ce:exitest}
 \E_x(\tau_0\wedge\tau_r)\leq\frac{f(x)}{c_0},
 \qquad
 \Prob_x(\tau_r<\tau_0)\leq\frac{f(x)}{f(r)}.
\end{equation}
Consequently, for every $t>0$,
\begin{equation}\label{ce:hitprob}
 \Prob_x(\tau_0>t)
 \leq\frac{x^{1-\beta}}{c_0t}
       +\frac{x^{1-\beta}}{r^{1-\beta}}
 \longrightarrow0\qquad (x\downarrow0).
\end{equation}
\end{lemma}

\begin{proof}
Since the coefficients are exact powers on $(0,r)$, direct calculation gives
\begin{equation}\label{ce:generatorf}
 \cL_-f(x)
 =-A_0\beta(1-\beta)x^{\alpha-\beta-1}-(1-\beta)B_0
 \leq-c_0.
\end{equation}
When $\beta=0$, the first term is zero and the inequality remains valid.

First fix $0<\varepsilon<x$ and write
\[
 \tau_\varepsilon=\inf\{s\geq0:X_s=\varepsilon\},
 \qquad \sigma_\varepsilon=\tau_\varepsilon\wedge\tau_r.
\]
Applying It\^o's formula to $f(X_{s\wedge\sigma_\varepsilon})$, taking expectations, and using \eqref{ce:generatorf}, we obtain
\begin{equation}\label{ce:dynkin}
 \E_x f(X_{s\wedge\sigma_\varepsilon})
 +c_0\E_x(s\wedge\sigma_\varepsilon)
 \leq f(x).
\end{equation}
Since $f\ge0$, letting $s\to\infty$ gives
\[
 \E_x\sigma_\varepsilon\leq\frac{f(x)}{c_0}.
\]
Moreover, $f(X_{s\wedge\sigma_\varepsilon})$ is a nonnegative supermartingale, so stopping and passing to the limit yield
\[
 f(r)\Prob_x(\tau_r<\tau_\varepsilon)
 \leq\E_x f(X_{\sigma_\varepsilon})\leq f(x).
\]
Let $\varepsilon\downarrow0$. The exit times $\sigma_\varepsilon$ increase to a limit with finite expectation. On paths that do not exit through $r$, continuity forces the state to approach zero at that finite limiting time. Hence the limit equals $\tau_0\wedge\tau_r$. Monotone convergence, together with monotone limits of the events, gives \eqref{ce:exitest}. This localization avoids applying It\^o's formula directly at zero when $f$ need not belong to $C^2([0,r])$.

Finally, the inclusion
\[
 \{\tau_0>t\}
 \subset\{\tau_0\wedge\tau_r>t\}\cup\{\tau_r<\tau_0\}
\]
combined with Markov's inequality and \eqref{ce:exitest} proves \eqref{ce:hitprob}.
\end{proof}

\subsection{Stochastic representation and continuity of the boundary input}

On $[0,\infty)$ take
\begin{equation}\label{ce:q}
 q(t)=1-e^{-t},
\end{equation}
and extend it by zero to the negative half-line. The extension is continuous, nondecreasing, and $1$-Lipschitz on $\R$. Define
\begin{equation}\label{ce:W}
 W(t,x)=\E_x\!\left[q(t-\tau_0)
                         \mathbf1_{\{\tau_0\leq t\}}\right],
 \qquad t\geq0,\quad x>0.
\end{equation}
The integrand is defined as zero when $\tau_0=\infty$. With the zero extension of $q$, it can also be written as $q((t-\tau_0)^+)$.

\begin{lemma}\label{ce:traces}
The function $W$ is bounded and satisfies
\begin{equation}\label{ce:bound}
 0\leq W(t,x)\leq q(t)\leq1,
 \qquad W(0,x)=0.
\end{equation}
For every finite $S>0$,
\begin{equation}\label{ce:zerotrace}
 \sup_{0\leq t\leq S}|W(t,x)-q(t)|\longrightarrow0
 \qquad (x\downarrow0),
\end{equation}
and
\begin{equation}\label{ce:inftytrace}
 \sup_{0\leq t\leq S}W(t,x)\longrightarrow0
 \qquad (x\to\infty).
\end{equation}
Moreover, $W\not\equiv0$, and for every $t>0,x>0$,
\begin{equation}\label{ce:stricttrace}
 W(t,x)<q(t).
\end{equation}
\end{lemma}

\begin{proof}
Inequality~\eqref{ce:bound} follows from nonnegativity and monotonicity of $q$. For $\eta>0$, split the expectation over $\{\tau_0\le\eta\}$ and its complement. The Lipschitz property and $0\le q\le1$ give
\begin{equation}\label{ce:uniformtraceestimate}
 \sup_{0\leq t\leq S}|W(t,x)-q(t)|
 \leq\eta+\Prob_x(\tau_0>\eta).
\end{equation}
For fixed $\eta$, let $x\downarrow0$ using \eqref{ce:hitprob}, and then let $\eta\downarrow0$, to obtain \eqref{ce:zerotrace}.

To control infinity, introduce the stopped martingale
\[
 N_s=\int_0^{s\wedge\tau_0}\sqrt{2a(X_\ell)}\,dB_\ell.
\]
It\^o's isometry and Doob's inequality give
\begin{equation}\label{ce:martbound}
 \E_x\sup_{0\leq s\leq S}|N_s|^2
 \leq4\E_x|N_S|^2\leq8M_aS.
\end{equation}
On $\{\tau_0\le S\}$, the stopped equation gives
\[
 N_{\tau_0}=-x+\int_0^{\tau_0}b(X_s)\,ds.
\]
Therefore, for $x>M_bS$,
\begin{equation}\label{ce:farhit}
 \Prob_x(\tau_0\leq S)
 \leq\Prob_x\!\left(\sup_{0\leq s\leq S}|N_s|
                         \geq x-M_bS\right)
 \leq\frac{8M_aS}{(x-M_bS)^2}.
\end{equation}
Since $W(t,x)\le\Prob_x(\tau_0\le t)$, this proves \eqref{ce:inftytrace}. Its trace at infinity is therefore zero.

For each $t>0$,
\begin{equation}\label{ce:nonzero}
 W(t,x)\geq q(t/2)\Prob_x(\tau_0\leq t/2).
\end{equation}
By \eqref{ce:hitprob}, the right-hand side tends to $q(t/2)>0$ as $x\downarrow0$, so $W$ is nonzero. On the other hand, a continuous path starting at $x>0$ has $\tau_0>0$ almost surely. Strict increase of $q$ on the positive half-line makes the integrand in \eqref{ce:W} strictly smaller than $q(t)$ almost surely, proving \eqref{ce:stricttrace}.
\end{proof}

\subsection{The interior equation and one-dimensional order preservation}

We first derive a mean-value identity from the strong Markov property and then invoke local uniformly parabolic regularity.

\begin{proposition}\label{ce:classical}
The function $W$ is smooth on $(0,\infty)\times(0,\infty)$ and satisfies
\begin{equation}\label{ce:linear}
 W_t-a(x)W_{xx}+b(x)W_x=0.
\end{equation}
With $W(t,0)=q(t)$, it is continuous on $[0,\infty)\times[0,\infty)$. For each $t\ge0$, the map $x\mapsto W(t,x)$ is nonincreasing. Consequently, $W$ satisfies the nonlinear interior equation \eqref{ce:hjb}.
\end{proposition}

\begin{proof}
\emph{Step 1: the local parabolic mean-value property.}
Choose $0<s_0<t$ and $D=(\varepsilon,R)$ with $0<\varepsilon<x<R<\infty$. Set
\[
 \tau_D=\inf\{s\geq0:X_s\notin D\},
 \qquad \sigma=\tau_D\wedge(t-s_0).
\]
The process has not reached zero before $\sigma$. By the strong Markov property, the hitting time after $\sigma$ decomposes into $\sigma$ plus the hitting time of a process restarted at $X_\sigma$. Hence
\begin{equation}\label{ce:meanvalue}
 W(t,x)=\E_x\bigl[W(t-\sigma,X_\sigma)\bigr].
\end{equation}
This identity follows directly from the stochastic representation \eqref{ce:W} and the tower property of conditional expectation.

On $\overline D$, $a$ has a positive lower bound and $a,b$ are smooth. Stochastic representation and interior regularity for locally uniformly parabolic operators imply that a bounded function satisfying \eqref{ce:meanvalue} is classical on smaller interior cylinders. Alternatively, obtain a distributional solution from the mean-value property and apply interior regularization; see \cite{Friedman1964,FlemingSoner}. Thus $W_t=\cL_-W$ and $W$ is smooth there. Since $s_0,D$ were arbitrary, \eqref{ce:linear} and smoothness hold throughout the interior.

By \eqref{ce:bound}, $W(t,x)\to0$ as $t\downarrow0$, uniformly for $x>0$. By \eqref{ce:zerotrace}, $W(t,x)\to q(t)$ as $x\downarrow0$, uniformly on finite time intervals. Together with interior continuity and $q(0)=0$, this gives joint continuity including the initial corner.

\emph{Step 2: pathwise order under common noise.}
Given $0<x_1<x_2$, construct $X^{x_1},X^{x_2}$ with the same Brownian motion. Their paths cannot cross while both are positive. Otherwise continuity would force a first meeting at a positive position. Stopping on a compact interior interval containing that position and restarting at the meeting time, local pathwise uniqueness forces the paths to coincide until exit, contradicting crossing. Localization on increasing compact interior intervals and passage to the limit give
\begin{equation}\label{ce:pathorder}
 X_s^{x_1}\leq X_s^{x_2},
 \qquad 0\leq s<\tau_0^{x_1}\wedge\tau_0^{x_2},
 \quad\hbox{almost surely}.
\end{equation}
If $\tau_0^{x_2}<\tau_0^{x_1}$, continuity and \eqref{ce:pathorder}, as $s\uparrow\tau_0^{x_2}$, give $X_{\tau_0^{x_2}}^{x_1}\le0$, contradicting the fact that the lower process has not hit zero. Hence
\begin{equation}\label{ce:tauorder}
 \tau_0^{x_1}\leq\tau_0^{x_2}\qquad\hbox{almost surely}.
\end{equation}
After the lower process hits zero it is absorbed, while the upper process stays nonnegative, so the entire stopped paths remain ordered. Order preservation follows from continuity of the one-dimensional paths and pathwise uniqueness.

For fixed $t$, the map $s\mapsto q((t-s)^+)$ is nonincreasing. Equations~\eqref{ce:tauorder} and \eqref{ce:W} therefore give
\begin{equation}\label{ce:Worder}
 W(t,x_1)\geq W(t,x_2).
\end{equation}
Interior smoothness implies $W_x\le0$. Substitution into \eqref{ce:linear} yields
\begin{equation}\label{ce:signcheck}
 W_t-aW_{xx}-b|W_x|
 =W_t-aW_{xx}+bW_x=0,
\end{equation}
Thus $W$ satisfies the interior HJB equation.
\end{proof}

\subsection{Nonuniqueness and its boundary origin}

We now prove the nonuniqueness statement of Theorem~\ref{ce:nonuniqueness}.

\begin{proof}
Use \eqref{ce:coefficients}. The zero function solves \eqref{ce:zeroproblem}, and Proposition~\ref{ce:classical} shows that $W$ does too. Both are bounded, satisfy the same interior initial data and growth requirements, and extend continuously to the initial corner. Lemma~\ref{ce:traces} gives $W\not\equiv0$, proving nonuniqueness.

We also verify that $W$ fails the local nondecreasingness condition (H6). Fix $t>0$. If $W(t,\cdot)$ were nondecreasing on $(0,r)$ for some $r>0$, \eqref{ce:Worder} would make it both nonincreasing and nondecreasing there, hence constant. By \eqref{ce:zerotrace} the constant would be $q(t)$, contradicting \eqref{ce:stricttrace}. Thus $W$ fails to be nondecreasing near zero at every positive time.

If comparison without boundary data remained valid after removing monotonicity, applying it to subsolution $W$ and supersolution zero would give $W\le0$ from their common initial data, contradicting nonnegativity and nontriviality.
\end{proof}

\begin{remark}\label{ce:mechanism}
The two solutions satisfy the same initial data and growth conditions at infinity, but their traces at zero are zero and $q(t)$, respectively, with $q(0)=0$. Through the hitting-time representation, the linear diffusion generated by $\mathcal L_-$ transmits the latter trace to the interior. Assumption (H6) excludes this solution by requiring local nondecreasingness near zero.
\end{remark}

\section{Supplementary calculations: hitting-time Laplace transforms and explicit representations}\label{sec:explicit}

The probabilistic construction in the preceding section already proves that comparison may fail without a boundary condition. Here we compute the Laplace transform of the associated first hitting time to describe how boundary data introduced by the negative-drift linear diffusion appear in the time Laplace transform. We use global power-law coefficients, first transforming the interior ordinary differential equation for general exponents, and then determining the probabilistic endpoint conditions and an explicit solution for
\[
 a(x)=A_0x^2,\qquad b(x)=B_0x^\beta,\qquad
 A_0,B_0>0,\quad 0\leq\beta<1.
\]
This choice still satisfies our growth assumptions at infinity.
The distributions and Laplace transforms of Brownian exponential functionals have been studied systematically in \cite{MatsumotoYor2005I,MatsumotoYor2005II}. In particular, \cite[Section~2, Proposition~2.3]{MatsumotoYor2005II} computes the Green function of a related diffusion using confluent hypergeometric functions. We apply this classical framework to the linear diffusion generated by \(\mathcal L_-\) to further describe the relation between boundary input and the hitting mechanism.

\subsection{Hitting times and Laplace transforms of two boundary inputs}

Let \(\tau_0\) be the first hitting time of zero for the linear diffusion generated by \(\mathcal L_-\), starting from \(x>0\), with the convention \(e^{-\lambda\tau_0}=0\) on \(\{\tau_0=\infty\}\). For \(\lambda>0\), set
\begin{equation}\label{ex:laplace-hitting}
 \varphi(x,\lambda)=\E_x[e^{-\lambda\tau_0}].
\end{equation}
First consider the unsmoothed hitting probability
\begin{equation}\label{ex:raw-hitting}
 w(t,x)=\Prob_x(\tau_0\leq t).
\end{equation}
By Tonelli's theorem,
\begin{align}
 \widehat w(x,\lambda)
 &=\int_0^\infty e^{-\lambda t}\Prob_x(\tau_0\leq t)\,dt \notag\\
 &=\E_x\!\left[\int_{\tau_0}^\infty e^{-\lambda t}\,dt\right]
 =\frac{\varphi(x,\lambda)}{\lambda}.
 \label{ex:laplace-raw}
\end{align}
Thus \(\varphi\) is the Laplace transform of the hitting time, whereas \(\widehat w\) is the time Laplace transform of its distribution function; they differ by the factor \(\lambda\).

To ensure continuity at the initial corner, the preceding section used \(q(t)=1-e^{-t}\) and
\begin{equation}\label{ex:smooth-input}
 W(t,x)=\E_x\!\left[q(t-\tau_0)\mathbf 1_{\{\tau_0\leq t\}}\right].
\end{equation}
Applying Tonelli's theorem again and setting \(s=t-\tau_0\), we obtain
\begin{align}
 \widehat W(x,\lambda)
 &=\E_x\!\left[e^{-\lambda\tau_0}
       \int_0^\infty e^{-\lambda s}q(s)\,ds\right] \notag\\
 &=\varphi(x,\lambda)
       \left(\frac1\lambda-\frac1{\lambda+1}\right)
 =\frac{\varphi(x,\lambda)}{\lambda(\lambda+1)}.
 \label{ex:laplace-smooth}
\end{align}
More generally, for bounded nonnegative boundary input \(q\), the transform of the corresponding representation is \(\widehat q(\lambda)\varphi(x,\lambda)\). Thus the time-dependent boundary input and the hitting mechanism determined by the spatial diffusion appear as the two factors \(\widehat q\) and \(\varphi\), respectively.

In the interior, the strong Markov property gives a local discounted mean-value property for \(\varphi\). More precisely, take \(0<\ell<x<r<\infty\), and let \(\tau_{\ell,r}\) denote the exit time from \((\ell,r)\). Then
\begin{equation}\label{ex:discounted-mean}
 \varphi(x,\lambda)
 =\E_x\!\left[e^{-\lambda\tau_{\ell,r}}
       \varphi(X_{\tau_{\ell,r}},\lambda)\right].
\end{equation}
On this interior interval the diffusion coefficient is smooth and strictly positive. The stochastic representation for the one-dimensional linear Dirichlet problem first identifies the classical solution in \eqref{ex:discounted-mean}, and hence yields the interior regularity of \(\varphi\); see \cite{KarlinTaylor}.
For general power-law coefficients, the associated interior ordinary differential equation is
\begin{equation}\label{ex:general-ode}
 A_0x^\alpha\varphi_{xx}-B_0x^\beta\varphi_x-\lambda\varphi=0,
 \qquad x>0,
\end{equation}
The next subsection transforms this interior ordinary differential equation for general exponents. The probabilistic representation and the condition at infinity are determined from the explicit process when the diffusion exponent is two.

\subsection{Change of variables for general power-law exponents}

Set
\begin{equation}\label{ex:general-change}
 \gamma=\beta-\alpha+1<0,\qquad y=x^\gamma,
 \qquad \varphi(x,\lambda)=\Phi(y).
\end{equation}
The following calculation applies to any interior \(C^2\) solution of \eqref{ex:general-ode}. Direct differentiation gives
\begin{align}
 \varphi_x
 &=\gamma x^{\gamma-1}\Phi'(y),\notag\\
 \varphi_{xx}
 &=\gamma^2x^{2\gamma-2}\Phi''(y)
   +\gamma(\gamma-1)x^{\gamma-2}\Phi'(y).
 \label{ex:general-derivatives}
\end{align}
Substitution into \eqref{ex:general-ode} yields
\begin{equation}\label{ex:general-substitution}
 \begin{aligned}
 &A_0\gamma^2x^{\alpha+2\gamma-2}\Phi''\\
 &\quad+\left[A_0\gamma(\gamma-1)x^{\alpha+\gamma-2}
       -B_0\gamma x^{\beta+\gamma-1}\right]\Phi'
 -\lambda\Phi=0.
 \end{aligned}
\end{equation}
Since \(\alpha+\gamma-2=\beta-1\) and \(\alpha+2\gamma-2=\beta+\gamma-1\), division by \(A_0\gamma^2x^{\beta-1}\) gives
\begin{equation}\label{ex:general-y-ode}
 y\Phi''(y)+\left(h+cy\right)\Phi'(y)
       -k y^{(1-\beta)/\gamma}\Phi(y)=0,
\end{equation}
where
\begin{equation}\label{ex:general-parameters}
 h=\frac{\gamma-1}{\gamma},\qquad
 c=-\frac{B_0}{A_0\gamma}>0,\qquad
 k=\frac{\lambda}{A_0\gamma^2}>0.
\end{equation}
For general exponents, the zeroth-order coefficient in \eqref{ex:general-y-ode} still contains a nontrivial power, so the equation is not directly a Kummer equation. When \(\alpha=2\), we have \(\gamma=\beta-1\), and hence
\[
 \frac{\beta-1}{\gamma}=1,
 \qquad \frac{1-\beta}{\gamma}=-1.
\]
Thus \eqref{ex:general-y-ode} reduces to
\begin{equation}\label{ex:alpha-two-y-ode}
 y^2\Phi''(y)+(hy+cy^2)\Phi'(y)-k\Phi(y)=0.
\end{equation}
This is the special case that can be further reduced to a confluent hypergeometric equation below.

\subsection{Explicit hitting-time representation and endpoint conditions when \texorpdfstring{$\alpha=2$}{alpha=2}}

Fix \(\alpha=2\). Before its first hitting time of zero, the linear diffusion generated by \(\mathcal L_-\) satisfies
\begin{equation}\label{ex:alpha-two-sde}
 dX_s=-B_0 X_s^\beta\,ds+\sqrt{2A_0}\,X_s\,dB_s,
 \qquad X_0=x>0.
\end{equation}
We use \(B_s\) for Brownian motion, while the positive constant \(B_0\) continues to denote the drift intensity. Let \(\kappa=1-\beta>0\) and set \(Y_s=X_s^\kappa\). After localization in the interior, It\^o's formula gives
\begin{align}
 dY_s
 &=\kappa X_s^{\kappa-1}\,dX_s
   +A_0\kappa(\kappa-1)X_s^\kappa\,ds\notag\\
 &=-\kappa B_0\,ds-A_0\beta\kappa Y_s\,ds
   +\kappa\sqrt{2A_0}\,Y_s\,dB_s.
 \label{ex:linear-y-sde}
\end{align}
Set
\begin{equation}\label{ex:stochastic-factor}
 E_s=\exp\!\left(-A_0\kappa s+\kappa\sqrt{2A_0}\,B_s\right),
 \qquad I_s=\int_0^sE_r^{-1}\,dr.
\end{equation}
Since \(\beta+\kappa=1\), \(E\) is exactly the stochastic exponential of the homogeneous part of \eqref{ex:linear-y-sde}. Variation of constants yields
\begin{equation}\label{ex:explicit-y-solution}
 Y_s=E_s\left(x^\kappa-\kappa B_0 I_s\right),
 \qquad 0\leq s<\tau_0,
\end{equation}
and
\begin{equation}\label{ex:explicit-hitting-time}
 \tau_0(x)=\inf\left\{s\geq0:
       I_s\geq\frac{x^\kappa}{\kappa B_0}\right\}.
\end{equation}
After hitting zero, the process is extended according to the absorbing convention above.
To identify the standard Brownian exponential functional, set
\(\delta=A_0\kappa^2/2\) and \(\widehat B_u=-\sqrt\delta\,B_{u/\delta}\).
Then \(\widehat B\) is again a standard Brownian motion, and
\[
 I_s=\delta^{-1}\mathsf A_{\delta s}^{(1/\kappa)},\qquad
 \mathsf A_v^{(\mu)}=\int_0^v\exp\{2(\widehat B_r+\mu r)\}\,dr.
\]
Thus \eqref{ex:explicit-hitting-time} is the inverse clock of the standard exponential functional at a prescribed positive threshold. Its distribution is related to the classical results through
\(\{\tau_0(x)\le s\}=\{I_s\ge x^\kappa/(\kappa B_0)\}\).

For almost every Brownian path, \(E_s>0\), so \(I_s\) is continuous, strictly increasing, and finite on each finite time interval. Moreover, since \(B_s/s\to0\) almost surely,
\[
 \frac1s\log E_s^{-1}
 =A_0\kappa-\kappa\sqrt{2A_0}\,\frac{B_s}{s}
 \longrightarrow A_0\kappa>0.
\]
Hence \(I_s\to\infty\) as \(s\to\infty\). This proves that \(\tau_0(x)\) is almost surely finite for every finite \(x>0\), and that \eqref{ex:explicit-y-solution} cannot tend to infinity in finite time before hitting zero.

On the same Brownian path, \eqref{ex:explicit-hitting-time} represents \(\tau_0(x)\) as the inverse of the same strictly increasing function \(I\) at different thresholds. Therefore
\begin{equation}\label{ex:pathwise-hitting-limits}
 \tau_0(x)\longrightarrow0\quad(x\downarrow0),\qquad
 \tau_0(x)\longrightarrow\infty\quad(x\to\infty)
 \quad\text{almost surely}.
\end{equation}
By bounded convergence, \eqref{ex:laplace-hitting} satisfies
\begin{equation}\label{ex:phi-endpoints}
 \lim_{x\downarrow0}\varphi(x,\lambda)=1,
 \qquad
 \lim_{x\to\infty}\varphi(x,\lambda)=0.
\end{equation}
The second endpoint condition follows from the explicit process representation for \(\alpha=2\).

Consequently, the desired transform is a bounded solution of the ordinary differential boundary-value problem
\begin{equation}\label{ex:alpha-two-bvp}
 \begin{cases}
 A_0x^2\varphi_{xx}-B_0x^\beta\varphi_x-\lambda\varphi=0,
       &x>0,\\
 \varphi(0+,\lambda)=1,\qquad
 \varphi(+\infty,\lambda)=0
 \end{cases}
\end{equation}
This solution is unique. Indeed, the difference \(v\) of two bounded solutions tends to zero at both endpoints. Apply the maximum principle to \(A_0x^2v''-B_0x^\beta v'-\lambda v=0\) on \([\ell,r]\), and let \(\ell\downarrow0\) and \(r\to\infty\), to obtain \(v\equiv0\).

\subsection{Reduction to Kummer's equation and normalization}

In \eqref{ex:alpha-two-y-ode}, set
\begin{equation}\label{ex:z-change}
 z=cy=cx^\gamma,\qquad \Phi(y)=G(z),
 \qquad \gamma=\beta-1<0.
\end{equation}
Since \(\Phi'=cG'\) and \(\Phi''=c^2G''\), the equation becomes
\begin{equation}\label{ex:g-ode}
 z^2G''+(hz+z^2)G'-kG=0.
\end{equation}
Next set
\begin{equation}\label{ex:kummer-ansatz}
 G(z)=z^\theta e^{-z}Z(z),
\end{equation}
where \(\theta\) is to be determined. Differentiating term by term gives
\begin{align}
 G'(z)
 &=z^\theta e^{-z}
       \left[Z'(z)+\left(\frac\theta z-1\right)Z(z)\right],
       \label{ex:g-prime}\\
 G''(z)
 &=z^\theta e^{-z}\left[
 Z''(z)+2\left(\frac\theta z-1\right)Z'(z)
 +\left(\frac{\theta(\theta-1)}{z^2}
        -\frac{2\theta}{z}+1\right)Z(z)\right].
       \label{ex:g-second}
\end{align}
Substituting \eqref{ex:g-prime}--\eqref{ex:g-second} into \eqref{ex:g-ode} and canceling the positive factor \(z^\theta e^{-z}\), we obtain
\begin{equation}\label{ex:z-before-root}
 \begin{aligned}
 &z^2 Z''+\bigl[(2\theta+h)z-z^2\bigr]Z'\\
 &\quad+\bigl[\theta(\theta-1+h)-k-(\theta+h)z\bigr]Z=0.
 \end{aligned}
\end{equation}
Choose \(\theta\) to satisfy the indicial equation
\begin{equation}\label{ex:indicial-equation}
 \theta(\theta-1+h)-k=0,
 \quad\text{equivalently}\quad
 \theta^2-\frac{\theta}{\gamma}
       -\frac{\lambda}{A_0\gamma^2}=0.
\end{equation}
Since \(\gamma<0\), its positive root is
\begin{equation}\label{ex:theta-positive}
 \theta=
 -\frac{\sqrt{1+4\lambda/A_0}-1}{2\gamma}>0,
\end{equation}
The other root, \((1+\sqrt{1+4\lambda/A_0})/(2\gamma)\), is negative. Using the positive root to cancel the constant term in \eqref{ex:z-before-root} and then dividing by \(z\), we obtain
\begin{equation}\label{ex:kummer-equation}
 zZ''+(b_K-z)Z'-a_K Z=0,
\end{equation}
where
\begin{equation}\label{ex:kummer-parameters}
 a_K=\theta+h=\theta+\frac{\gamma-1}{\gamma},
 \qquad
 b_K=2\theta+h=2\theta+\frac{\gamma-1}{\gamma}.
\end{equation}
This is the standard confluent hypergeometric equation of Kummer \cite{NIST2010}. Denote its solution of the first kind by
\[
 M(a,b,z)={}_1F_1(a;b;z).
\]
Since \(a_K>0\), \(b_K>1\), and \(b_K-a_K=\theta>0\), this solution is analytic at \(z=0\) and satisfies \(M(a_K,b_K,z)=1+O(z)\). The corresponding \(G\) has order \(z^\theta\) and tends to zero as \(z\downarrow0\), equivalently as \(x\to\infty\). A second independent solution is Tricomi's function \(U(a_K,b_K,z)\), whose leading term as \(z\downarrow0\) is
\[
 U(a_K,b_K,z)
 \sim\frac{\Gamma(b_K-1)}{\Gamma(a_K)}z^{1-b_K}.
\]
After multiplication by \(z^\theta e^{-z}\), the power becomes \(\theta+1-b_K=1/\gamma-\theta<0\), so this term diverges. The condition at infinity in \eqref{ex:phi-endpoints} therefore excludes this branch and gives
\begin{equation}\label{ex:unnormalized-kummer}
 \varphi(x,\lambda)
 =C\,z^\theta e^{-z}M(a_K,b_K,z),
 \qquad z=cx^\gamma.
\end{equation}

The remaining constant is determined at zero. As \(x\downarrow0\), we have \(z\to\infty\). Along the positive real axis, Kummer's function satisfies
\begin{equation}\label{ex:kummer-large-z}
 M(a_K,b_K,z)
 \sim\frac{\Gamma(b_K)}{\Gamma(a_K)}
       e^z z^{a_K-b_K}
 =\frac{\Gamma(b_K)}{\Gamma(a_K)}e^z z^{-\theta}.
\end{equation}
The limit at zero in \eqref{ex:unnormalized-kummer} is therefore \(C\Gamma(b_K)/\Gamma(a_K)\), whence
\begin{equation}\label{ex:phi-kummer-z}
 \boxed{\displaystyle
 \varphi(x,\lambda)
 =\frac{\Gamma(a_K)}{\Gamma(b_K)}
       (cx^\gamma)^\theta e^{-cx^\gamma}
       M(a_K,b_K,cx^\gamma).}
\end{equation}
Expanding the power factor gives the equivalent form
\begin{equation}\label{ex:phi-kummer-x}
 \varphi(x,\lambda)
 =c^\theta\frac{\Gamma(a_K)}{\Gamma(b_K)}
       x^{\gamma\theta}e^{-cx^\gamma}
       M(a_K,b_K,cx^\gamma).
\end{equation}
The factor \(c^\theta\) comes from \(z^\theta=(cx^\gamma)^\theta\) and is consistent with normalization at zero.

Formula \eqref{ex:phi-kummer-z} satisfies the equation and both endpoint conditions in \eqref{ex:alpha-two-bvp}, and has finite limits at both ends, so it is bounded. By uniqueness, it coincides with the probabilistically defined \(\varphi\) in \eqref{ex:laplace-hitting}. Substitution into \eqref{ex:laplace-raw} or \eqref{ex:laplace-smooth} then gives the time Laplace transform of \(w\) or \(W\), respectively.

\subsection{An example verified by direct substitution}

Take
\[
 A_0=1,\qquad B_0=2,\qquad \beta=0,\qquad \lambda=2.
\]
Then \(\gamma=-1\), \(c=2\), \(\theta=1\), \(a_K=3\), and \(b_K=4\). Using the integral representation
\[
 M(3,4,z)=3\int_0^1e^{zs}s^2\,ds,
\]
formula \eqref{ex:phi-kummer-z} becomes
\begin{align}
 \varphi(x,2)
 &=z\int_0^1e^{-z(1-s)}s^2\,ds\notag\\
 &=1-\frac2z+\frac{2}{z^2}(1-e^{-z})
 =1-x+\frac{x^2}{2}(1-e^{-2/x}),
 \qquad z=\frac2x.
 \label{ex:elementary-example}
\end{align}
Direct differentiation yields
\begin{align*}
 \varphi_x(x,2)&=-1+x-(x+1)e^{-2/x},\\
 \varphi_{xx}(x,2)&=1-
       \left(1+\frac2x+\frac{2}{x^2}\right)e^{-2/x}.
\end{align*}
Termwise substitution verifies
\[
 x^2\varphi_{xx}(x,2)-2\varphi_x(x,2)-2\varphi(x,2)=0.
\]
Moreover, \(\varphi(x,2)\to1\) as \(x\downarrow0\), while Taylor expansion gives \(\varphi(x,2)\sim2/(3x)\) as \(x\to\infty\), consistently with \eqref{ex:phi-endpoints}. This gives an elementary expression satisfying both the equation and the endpoint normalization conditions.

\section*{Acknowledgements}
The author sincerely thanks Professor Jiguang Bao for his guidance, especially for his specific suggestions on the structure of the paper, the organization of the abstract and introduction, and the presentation of the main results.

\section*{Use of generative artificial intelligence}
During the preparation of this manuscript, the author used ChatGPT to improve the wording, clarity, and organization of the exposition and to translate the manuscript. ChatGPT was also used to check selected proofs and to address isolated, nonessential gaps in the proofs. The author has re-reviewed the manuscript and takes full responsibility for its content.

\renewcommand{\refname}{References}


\addcontentsline{toc}{section}{References}
\begin{thebibliography}{99}
\bibitem{Feller1952}
W. Feller, The parabolic differential equations and the associated semigroups of transformations,
\emph{Ann. of Math. (2)}, 55 (1952), 468--519.

\bibitem{OleinikRadkevich}
O. A. Ole\u{\i}nik and E. V. Radkevi\v{c},
Second order equations with nonnegative characteristic form,
\emph{Mathematical Analysis, 1969} (Russian), Itogi Nauki, Seriya Matematika,
VINITI, Moscow, 1971, 7--252.

\bibitem{KarlinTaylor}
S. Karlin and H. M. Taylor, \emph{A Second Course in Stochastic Processes},
Academic Press, New York, 1981.

\bibitem{Lions1983II}
P.-L. Lions, Optimal control of diffusion processes and Hamilton--Jacobi--Bellman equations.
II. Viscosity solutions and uniqueness,
\emph{Comm. Partial Differential Equations}, 8 (1983), no. 11, 1229--1276.

\bibitem{Ishii1984}
H. Ishii, Uniqueness of unbounded viscosity solution of Hamilton--Jacobi equations,
\emph{Indiana Univ. Math. J.}, 33 (1984), no. 5, 721--748.

\bibitem{Ishii1989}
H. Ishii, On uniqueness and existence of viscosity solutions of fully nonlinear second-order elliptic PDE's,
\emph{Comm. Pure Appl. Math.}, 42 (1989), no. 1, 15--45.

\bibitem{IshiiLions1990}
H. Ishii and P.-L. Lions, Viscosity solutions of fully nonlinear second-order elliptic partial differential equations,
\emph{J. Differential Equations}, 83 (1990), no. 1, 26--78.

\bibitem{CIL1992}
M. G. Crandall, H. Ishii and P.-L. Lions,
User's guide to viscosity solutions of second order partial differential equations,
\emph{Bull. Amer. Math. Soc. (N.S.)}, 27 (1992), no. 1, 1--67.

\bibitem{FlemingSoner}
W. H. Fleming and H. M. Soner, \emph{Controlled Markov Processes and Viscosity Solutions},
2nd ed., Springer, New York, 2006.

\bibitem{DaLioLey2006}
F. Da Lio and O. Ley, Uniqueness results for second-order Bellman--Isaacs equations under quadratic growth
assumptions and applications,
\emph{SIAM J. Control Optim.}, 45 (2006), no. 1, 74--106.

\bibitem{Amadori2007}
A. L. Amadori, Uniqueness and comparison properties of the viscosity solution to some singular HJB equations,
\emph{NoDEA Nonlinear Differential Equations Appl.}, 14 (2007), no. 3--4, 391--409.
\href{https://doi.org/10.1007/s00030-007-6009-9}{doi:10.1007/s00030-007-6009-9}.

\bibitem{KoikeLey2011}
S. Koike and O. Ley, Comparison principle for unbounded viscosity solutions of degenerate elliptic PDEs
with gradient superlinear terms,
\emph{J. Math. Anal. Appl.}, 381 (2011), no. 1, 110--120.

\bibitem{Friedman1964}
A. Friedman, \emph{Partial Differential Equations of Parabolic Type},
Prentice--Hall, Englewood Cliffs, 1964.

\bibitem{NIST2010}
F. W. J. Olver, D. W. Lozier, R. F. Boisvert and C. W. Clark (eds.),
\emph{NIST Handbook of Mathematical Functions}, Cambridge University Press, Cambridge, 2010.

\bibitem{BardiCesaroniRossi2016}
M. Bardi, A. Cesaroni and L. Rossi,
Nonexistence of nonconstant solutions of some degenerate Bellman equations and applications to stochastic control,
\emph{ESAIM Control Optim. Calc. Var.}, 22 (2016), no. 3, 842--861.
\href{https://doi.org/10.1051/cocv/2015033}{doi:10.1051/cocv/2015033}.

\bibitem{CastorinaCesaroniRossi2016}
D. Castorina, A. Cesaroni and L. Rossi,
On a parabolic Hamilton--Jacobi--Bellman equation degenerating at the boundary,
\emph{Commun. Pure Appl. Anal.}, 15 (2016), no. 4, 1251--1263.
\href{https://doi.org/10.3934/cpaa.2016.15.1251}{doi:10.3934/cpaa.2016.15.1251}.

\bibitem{MatsumotoYor2005I}
H. Matsumoto and M. Yor,
Exponential functionals of Brownian motion, I: Probability laws at fixed time,
\emph{Probab. Surv.}, 2 (2005), 312--347.
\href{https://doi.org/10.1214/154957805100000159}{doi:10.1214/154957805100000159}.

\bibitem{MatsumotoYor2005II}
H. Matsumoto and M. Yor,
Exponential functionals of Brownian motion, II: Some related diffusion processes,
\emph{Probab. Surv.}, 2 (2005), 348--384.
\href{https://doi.org/10.1214/154957805100000168}{doi:10.1214/154957805100000168}.
\end{thebibliography}
\end{document}